\documentclass[11pt,a4paper]{article}

\usepackage[T1]{fontenc}
\usepackage[utf8]{inputenc}
\usepackage{amsmath,amsthm,mathtools}
\usepackage{newpxtext,newpxmath}
\usepackage[margin=28mm,top=27mm,bottom=30mm]{geometry}
\usepackage[final]{microtype}
\usepackage{xcolor}
\usepackage{tikz}
\usetikzlibrary{arrows.meta,automata,positioning}
\usepackage[font=small,labelfont=bf]{caption}
\usepackage{titlesec}
\usepackage{fancyhdr}
\usepackage{aliascnt}
\usepackage{needspace}

\definecolor{Navy}{HTML}{17344D}
\definecolor{Teal}{HTML}{006962}

\usepackage{hyperref}
\hypersetup{colorlinks=true,linkcolor=Navy,citecolor=Teal,urlcolor=Teal,
  pdftitle={Positive almost laws in every fixed unitary dimension},
  pdfauthor={Zeyu Chen},
  pdfsubject={Exact separation of positive binary words by measure-once quantum finite automata}}
\usepackage[capitalise,nameinlink,noabbrev]{cleveref}

\titleformat{\section}{\color{Navy}\sffamily\bfseries\large}{\thesection}{0.8em}{}
\titleformat{\subsection}{\color{Teal}\sffamily\bfseries\normalsize}{\thesubsection}{0.8em}{}
\titlespacing*{\section}{0pt}{16pt plus 3pt}{6pt}
\titlespacing*{\subsection}{0pt}{11pt plus 2pt}{4pt}

\fancypagestyle{plain}{\fancyhf{}\fancyfoot[C]{\footnotesize\sffamily\thepage}}

\theoremstyle{plain}
\newtheorem{theorem}{Theorem}[section]
\newaliascnt{proposition}{theorem}
\newtheorem{proposition}[proposition]{Proposition}
\aliascntresetthe{proposition}
\newaliascnt{lemma}{theorem}
\newtheorem{lemma}[lemma]{Lemma}
\aliascntresetthe{lemma}
\newaliascnt{corollary}{theorem}
\newtheorem{corollary}[corollary]{Corollary}
\aliascntresetthe{corollary}
\crefname{theorem}{Theorem}{Theorems}
\crefname{proposition}{Proposition}{Propositions}
\crefname{lemma}{Lemma}{Lemmas}
\crefname{corollary}{Corollary}{Corollaries}

\newcommand{\CC}{\mathbb{C}}
\newcommand{\RR}{\mathbb{R}}
\newcommand{\ZZ}{\mathbb{Z}}
\newcommand{\TT}{\mathbb{T}}
\newcommand{\norm}[1]{\lVert #1\rVert}
\newcommand{\hs}[1]{\lVert #1\rVert_{\mathrm{HS}}}
\newcommand{\pd}[1]{\operatorname{dist}(#1,\TT I)}
\newcommand{\Ad}{\operatorname{Ad}}
\newcommand{\ad}{\operatorname{ad}}
\newcommand{\Ecal}{\mathcal{E}}
\newcommand{\Lcal}{\mathcal{L}}
\newcommand{\kx}{\mathfrak{k}_x}
\newcommand{\hx}{\mathfrak{h}_x}
\DeclareMathOperator{\tr}{tr}
\DeclareMathOperator{\spn}{span}
\DeclareMathOperator{\lcm}{lcm}
\newcommand{\HH}{\mathfrak h}
\newcommand{\br}[2]{\langle #1,#2\rangle}
\newcommand{\half}{\tfrac12}

\begin{document}
\thispagestyle{plain}
\begin{center}
{\sffamily\bfseries\LARGE\color{Navy} Positive almost laws in every fixed\\[2pt] unitary dimension\par}
\vspace{6pt}
{\sffamily\large\color{Teal} Exact word separation by measure-once quantum finite automata\par}
\vspace{10pt}
{\large Zeyu Chen\par}
\vspace{3pt}
{\small School of Mathematical Sciences, Zhejiang University, Hangzhou,~Zhejiang~310058,~China\par}
\vspace{2pt}
{\small ORCID: \href{https://orcid.org/0009-0004-6437-5220}{0009-0004-6437-5220}\par}
\vspace{8pt}
{\small 14 December 2026}
\end{center}

\begin{abstract}
\noindent
In the exact word separation problem, a measure-once quantum finite automaton must accept one of two given words with probability one and the other with probability zero. Two states suffice when the letter counts differ. A recent counterexample shows that some pairs require three states. We prove that the required number of states is unbounded, even over a binary alphabet. More precisely, for every fixed $d$ and every $\varepsilon>0$, there are distinct words $u,v$ with the same letter counts such that $\|u(A,B)-v(A,B)\|<\varepsilon$ in operator norm for all $A,B\in U(d)$. Thus $u^{-1}v$ is an almost law with both words positive, and every $d$-state measure-once quantum finite automaton accepts the two words with probabilities differing by less than $\varepsilon$. In the induction on $d$, one pair of words from dimension $d-1$ works for all matrix pairs that split as direct sums or tensor products after a common power substitution. On the remaining inputs we correct the pair locally. Each correction may double the error elsewhere. We show that the number of corrections can be bounded in terms of $d$ alone, even though the region to be corrected depends on the initial pair.
\end{abstract}

\section{Introduction}\label{sec:intro}

Suppose we are given two distinct words $u$ and $v$. We may design a quantum finite automaton specifically for these two words, and we impose no condition on its behaviour on any other input. How much quantum memory is needed to distinguish $u$ and $v$ with certainty?

Consider first the words $ab$ and $ba$. A measure-once quantum finite automaton (MO-QFA)~\cite{MC00} can separate them with one qubit. Start in $|0\rangle$, let $a$ apply the Hadamard gate and let $b$ change the sign of $|1\rangle$. On $ab$ the final state is $(|0\rangle-|1\rangle)/\sqrt2$, whereas on $ba$ it is $(|0\rangle+|1\rangle)/\sqrt2$. A single measurement distinguishes the two states with certainty, even though the words have the same letter counts.

Belovs, Montoya and Yakary{\i}lmaz~\cite{BMY16} showed that two states suffice for nondeterministic separation of any two distinct words. In this mode one word is accepted with positive probability and the other with probability zero. They conjectured that two states still suffice if the positive probability is required to be one. When the letter counts agree, one can formulate their question in terms of two matrices $A,B\in SU(2)$. Writing $w(A,B)$ for the product specified by $w$, one asks whether the relative trace $\tr(u(A,B)^{-1}v(A,B))$ can vanish. Chen and Wu~\cite{CW26} developed sufficient conditions for such a choice using trace geometry. Recently, Arnous~\cite{Arn26} disproved the conjecture. For the pair
\[
 u=\mathtt{abbabaabbababa},\qquad v=\mathtt{bababaabbabaab},
\]
the minimum relative trace is $47/64$. Arnous also gave an exact separator for this pair with three states, using a real initial vector and rotations of $\RR^3$ as transitions.

This leaves a natural question. Could three states, or some larger fixed number, suffice for all pairs? Let $d_0$ be the least such number for binary words, with $d_0=\infty$ if no finite bound exists. We prove that $d_0=\infty$. In fact, for any prescribed number of states, we can make the two final states arbitrarily close for \emph{every} choice of the transitions and the initial state.

To understand the restriction imposed by the input alphabet, consider the relative product $u(A,B)^{-1}v(A,B)$. A nontrivial group word whose values are uniformly close to the identity on a group is called an \emph{almost law} at the corresponding accuracy. Thom~\cite[Corollary~3.3]{Tho13} proved that $U(d)$ admits arbitrarily accurate almost laws for each fixed $d$. A group word can use $a^{-1}$ and $b^{-1}$ at any position. For two positive words $u,v$, however, all inverse letters in the reduced form of $u^{-1}v$ precede all positive letters. A general product of commutators need not have this property.

Our starting point is the observation that $ucv$ and $vcu$ have the same value wherever $c$ acts as the inverse of $u$ up to a scalar. Near an irreducible pair of matrices we can approximate such an inverse by a positive word $c$. This lets us correct a pair of words on one neighbourhood at a time. Each correction can double the error elsewhere, regardless of the length of $c$. Thus a bound on the number of corrections tells us how accurate the initial pair must be.

We proceed by induction on the dimension. A pair from the preceding dimension already works on a neighbourhood of the inputs that decompose into smaller blocks or tensor factors after a common power substitution. On the compact remainder we use local corrections to construct \emph{auxiliary} words. In this way we can approximate a word containing inverses by a ratio $pq^{-1}$ of positive words. We may use as many corrections as needed to construct $p$ and $q$, since the original pair remains unchanged.

The point of the ratio is that we can use $p$ and $q$ separately. If conjugation by $pq^{-1}$ moves a matrix by a given distance, conjugation by at least one of $p,q$ moves it by at least half that distance. We choose the auxiliary words so that at every input in the remainder their positive factors form a tuple in a fixed compact family of irreducible tuples. This family depends only on $d$. A single finite cover of the family then bounds the number of corrections applied to the original pair.

\section{From exact separation to positive almost laws}\label{sec:prelim}

A measure-once quantum finite automaton (MO-QFA) with $d$ states over $\{a,b\}$ consists of an initial unit vector $\psi\in\CC^d$, two unitary matrices $U_a,U_b\in U(d)$ and an orthogonal projection $P$ onto the accepting subspace~\cite{MC00}. On input $w=x_1\cdots x_l$, its final state and acceptance probability are
\[
 \psi_w=U_{x_l}\cdots U_{x_1}\psi,\qquad
 p(w)=\norm{P\psi_w}^2 .
\]
Here $\norm{\cdot}$ denotes the Euclidean norm for vectors and the operator norm for matrices. The automaton separates $u$ and $v$ \emph{exactly} if it accepts one with probability one and the other with probability zero.

For example, write $|w|_a$ for the number of occurrences of $a$ in $w$. If $|u|_a-|v|_a=k\ne0$, choose
\[
 \psi=\frac1{\sqrt2}\binom{1}{1},\qquad
 U_a=\begin{pmatrix}1&0\\0&e^{i\pi/k}\end{pmatrix},\qquad U_b=I .
\]
The two final states are orthogonal, so the projection onto the first separates the words exactly. The same argument applies to $b$. We call $(u,v)$ a \emph{balanced pair} if $u\ne v$, $|u|_a=|v|_a$ and $|u|_b=|v|_b$.

A \emph{positive word} belongs to $\{a,b\}^*$, which includes the empty word. A \emph{signed word} may also contain $a^{-1}$ and $b^{-1}$. For $x=(A,B)\in U(d)^2$, write $w(x)=w(A,B)$ for the product in the written order, with $a,b$ evaluated at $A,B$ and inverse letters evaluated at $A^{-1},B^{-1}$. In particular, $(uv)(x)=u(x)v(x)$ and the empty word gives $I$. Put
\[
 \delta_{u,v}(x)=\norm{u(x)-v(x)},\qquad
 S_d(u,v)=\max_{x\in U(d)^2}\delta_{u,v}(x).
\]
The maximum exists by compactness. For $x=(U_a^\top,U_b^\top)$ the automaton applies $M_w=w(x)^\top$ to $\psi$. Transposition preserves the operator norm, so
\begin{equation}\label{eq:states}
 \norm{\psi_u-\psi_v}\le S_d(u,v).
\end{equation}
Exact separation forces one state to lie in the range of $P$ and the other in its kernel. The left side of \eqref{eq:states} must then be $\sqrt2$.

This also explains the trace condition in dimension two. For a balanced pair, scalar phases of the letters cancel in $M_u^*M_v$, which therefore belongs to $SU(2)$. As $\psi$ varies, $\br{\psi}{M_u^*M_v\psi}$ runs through the line segment joining its eigenvalues $e^{i\theta}$ and $e^{-i\theta}$. This segment contains zero exactly when the trace vanishes. Since $u(x)$ is unitary, $M_u^*=(u(x)^\top)^*=(u(x)^{-1})^\top$. Hence
\[
 \tr(M_u^*M_v)
 =\tr\bigl((v(x)u(x)^{-1})^\top\bigr)
 =\tr\bigl(u(x)^{-1}v(x)\bigr).
\]
In higher dimensions we use the distance estimate \eqref{eq:states}.

Since $\norm{u(x)-v(x)}=\norm{u(x)^{-1}v(x)-I}$, a balanced pair with small $S_d$ gives an almost law of the special form $u^{-1}v$. We call such a pair a \emph{positive almost law}.

\begin{theorem}\label{thm:main}
For every integer $d\ge1$ and every $\varepsilon>0$, there is a balanced pair $(u,v)$ of positive binary words such that $S_d(u,v)<\varepsilon$.
\end{theorem}

For a single pair, the discrepancy is nondecreasing with the dimension. Indeed, appending identity blocks to both input matrices gives
\begin{equation}\label{eq:padding}
 S_{d'}(u,v)\le S_d(u,v)\qquad (1\le d'\le d).
\end{equation}
This observation allows us to choose one sequence for all fixed dimensions. It also gives an obstruction to separation with a fixed positive difference in acceptance probabilities.

\begin{corollary}\label{cor:sequence}
There is a sequence of balanced pairs $(u_N,v_N)$ such that for every $N\ge1$,
\[
 \max_{1\le d\le N}S_d(u_N,v_N)<1/N .
\]
Every MO-QFA with at most $N$ states satisfies $|p(u_N)-p(v_N)|<1/N$. In particular, the number of states required for exact separation is unbounded.
\end{corollary}

\begin{proof}
Choose the $N$th pair by \cref{thm:main} in dimension $N$ with $\varepsilon=1/N$, and apply \eqref{eq:padding}. To bound the probability difference, put $Q=P-\half I$. Since the two states are unit vectors, subtracting $\half I$ leaves the difference unchanged. Thus
\[
 \begin{aligned}
 |p(u)-p(v)|
 &=\big|\br{\psi_u}{Q\psi_u}-\br{\psi_v}{Q\psi_v}\big|\\
 &\le 2\norm{Q}\norm{\psi_u-\psi_v}
 =\norm{\psi_u-\psi_v}\le S_d(u,v).
 \end{aligned}
\]
Applying this bound to $(u_N,v_N)$ proves the claim.
\end{proof}

\section{How many local corrections suffice?}\label{sec:architecture}

Suppose we have found two words whose products are close on part of $U(d)^2$. How can we improve them on the rest of the domain without losing the estimate already obtained? The operation we use is
\begin{equation}\label{eq:gluing}
 (u,v)\longmapsto (ucv,vcu),
\end{equation}
where $c$ is a positive word. If $u,v$ form a balanced pair, so do the new words. In particular, the new words are distinct because their initial blocks $u$ and $v$ are distinct and have equal length.

\subsection{What one correction costs}

Fix $x=(A,B)$, write $U=u(x)$, $W=v(x)$ and $C=c(x)$. If $C=U^{-1}$, both new words evaluate to $W$. More generally, if $UC=\zeta I$, both evaluate to $\zeta W$. For an approximate inverse, the identity
\[
 UCW-WCU=(UC-\zeta I)(W-U)-(W-U)(CU-\zeta I)
\]
holds for every scalar $\zeta$. Taking $\zeta=0$ gives a bound of $2\norm{W-U}$ on the whole domain. To exploit a good approximation to the inverse, minimize over $\zeta$ on the unit circle $\TT$. Since $CU$ and $UC$ are unitarily conjugate, the two bounds give
\begin{equation}\label{eq:two-bounds}
 \delta_{ucv,vcu}(x)\le 2\,\delta_{u,v}(x)\min\{1,\pd{UC}\},
 \qquad \pd{G}=\min_{|\zeta|=1}\norm{G-\zeta I}.
\end{equation}
We call a set $\Omega\subset U(d)^2$ an \emph{inverse patch} if, for every $\eta>0$, there exist positive words $f_a,f_b$ such that
\[
 \pd{A f_a(x)}<\eta,\qquad \pd{B f_b(x)}<\eta
 \qquad(x=(A,B)\in\Omega).
\]
The words must work throughout $\Omega$, while the two phases may vary with $x$. On such a set we can invert any positive word $u=x_1\cdots x_l$ up to a scalar. For $l\ge1$, choose the two approximations to accuracy $\eta/l$ and put $c=f_{x_l}\cdots f_{x_1}$. Replacing each successive innermost pair by its nearest scalar costs at most $\eta/l$, by unitary invariance. Thus $\pd{u(x)c(x)}<\eta$ on $\Omega$. For the empty word take $c$ empty as well.

\begin{lemma}\label{lem:gluing}
Let $K$ be covered by $J$ inverse patches. Given positive words $u,v$ of arbitrary lengths and $\tau>0$, there are positive words $u',v'$ beginning with $u,v$, respectively, such that
\[
 \delta_{u',v'}(x)<\tau\quad(x\in K),\qquad
 \delta_{u',v'}(x)\le2^J\delta_{u,v}(x)\quad(x\in U(d)^2).
\]
If $(u,v)$ is balanced, then $(u',v')$ is balanced.
\end{lemma}

\begin{proof}
Order the patches arbitrarily. At step $j$ choose $c$ to invert the \emph{current} first word on the $j$th patch to accuracy $\tau 2^{-(J-j)}/4$ up to a scalar. Apply \eqref{eq:gluing}. Since the discrepancy of two unitaries is at most two, \eqref{eq:two-bounds} makes the new discrepancy less than $\tau 2^{-(J-j)}$ there. The remaining $J-j$ steps can increase it by a factor of at most $2^{J-j}$. Each step retains both prefixes and preserves balanced pairs.
\end{proof}

\subsection{Where a lower-dimensional pair works}

Why do we need an initial pair at all? One might try to cover $U(d)^2$ by inverse patches and start with $ab,ba$. This fails near reducible inputs. For example, no inverse patch contains a neighbourhood of $(I,I)$ when $d\ge2$. Along $A=\operatorname{diag}(e^{it},1,\ldots,1)$, $B=I$, the product $Af_a(A,B)$ has first entry $e^{int}$ and second entry $1$, where $n=1+|f_a|_a\ge1$. For $0<\tau\le\pi$ the interval $[0,\tau]$ always contains $t=\tau/n$, at which the two entries differ by $|e^{i\tau}-1|$.

A pair $(A,B)$ is called \emph{reducible} if it has a common proper nonzero invariant subspace. Otherwise it is \emph{irreducible}. For a reducible pair let $P$ be the orthogonal projection onto this subspace. Since $A,B$ are unitary, both commute with $P$. Replacing $A$ by $Ae^{itP}$ multiplies $Af_a(A,B)$ by $e^{intP}$. If the products at $t$ and at zero are each within $\eta$ of scalar unitaries, then $\pd{e^{intP}}\le2\eta$. For $0<\tau\le\pi$, take $t=\tau/n$. The eigenvalues $1,e^{i\tau}$ give $2\eta\ge\sin(\tau/2)$. This rules out an inverse patch containing such a neighbourhood.

Reducibility also tells us how to proceed. In a suitable basis both matrices are block diagonal, so every word acts separately on two spaces of smaller dimension. A pair of words with small discrepancy in dimension $d-1$ already has small discrepancy here. The same argument works for a common tensor decomposition, with a factor of two in the estimate.

A pair may acquire such a decomposition after taking powers. For instance, a matrix interchanging two summands preserves each of them after squaring. For $d\ge2$ put
\[
 L=\lcm(1,2,\ldots,32^d).
\]
The bound $32^d$ comes from dividing each of $d$ eigenangle circles into $32$ arcs in \cref{lem:powers}. It also covers all the permutation cycles in \cref{sec:exceptional}, whose lengths are at most $d^2$.
Let $\Ecal$ consist of the pairs $(A,B)$ for which, after one simultaneous unitary change of basis, the powered pair $(A^L,B^L)$ has one of the forms
\begin{equation}\label{eq:exceptional}
 (A_1\oplus A_2,B_1\oplus B_2)
 \qquad\text{or}\qquad
 (A_1\otimes A_2,B_1\otimes B_2),
\end{equation}
where $A_i,B_i\in U(d_i)$ and $1\le d_i<d$. In the first case $d_1+d_2=d$, and in the second $d_1d_2=d$. The set $\Ecal$ is compact, since there are only finitely many possible dimensions and each family in \eqref{eq:exceptional}, including the changes of basis, is a continuous image of a compact space.

Suppose $S_{d-1}(u_0,v_0)\le\eta$. Substituting $a^L,b^L$ for $a,b$ in $u_0,v_0$ gives words $u,v$ with
\begin{equation}\label{eq:seed}
 \delta_{u,v}(x)\le 2\eta \qquad(x\in\Ecal).
\end{equation}
Indeed, set $U_i=u_0(A_i,B_i)$ and $W_i=v_0(A_i,B_i)$. By \eqref{eq:padding}, $\norm{U_i-W_i}\le\eta$. For a direct sum the discrepancy is the larger of these two norms. For a tensor product, use
\[
 U_1\otimes U_2-W_1\otimes W_2
  =(U_1-W_1)\otimes U_2+W_1\otimes(U_2-W_2).
\]

\subsection{The order of the choices}

By continuity, a sufficiently accurate initial pair works on some open neighbourhood $O$ of $\Ecal$. We would like to correct it on the compact remainder $K=U(d)^2\setminus O$. There is a difficulty with this plan. If we need $J$ corrections on $K$, then by \cref{lem:gluing} we should start with an error smaller than $2^{-J}\varepsilon$ on $O$. But changing the initial pair may change $O$, hence $K$ and the number of corrections required. A finite cover for each individual $K$ would leave this dependence unresolved.

The following proposition allows us to choose $J$ first.

\begin{proposition}\label{prop:bounded-cover}
For every $d\ge2$ there is an integer $J_d$ such that each compact set $K\subset U(d)^2\setminus\Ecal$ can be covered by at most $J_d$ inverse patches.
\end{proposition}

The patches themselves may depend on $K$. In particular, neither their sizes nor the lengths of the words used on them need to be controlled. Here is how the bound resolves the dependence on the initial pair.

\begin{proof}[Proof of \cref{thm:main} from \cref{prop:bounded-cover}]
For $d=1$, take $u=ab$ and $v=ba$. Let $d\ge2$, assume the theorem in dimension $d-1$, and fix $J_d$ as above. Given $\varepsilon>0$, choose a balanced pair $(u_0,v_0)$ with
\[
 S_{d-1}(u_0,v_0)<2^{-J_d-2}\varepsilon.
\]
The power substitution preserves equal counts and is injective, since we can decode its image in blocks of length $L$. By \eqref{eq:seed} the resulting balanced pair $(u,v)$ satisfies
\[
 \Ecal\subset O=\{x:\delta_{u,v}(x)<2^{-J_d-1}\varepsilon\}.
\]
Apply \cref{prop:bounded-cover} to the complement $K$ of $O$, and then \cref{lem:gluing} with $\tau=\varepsilon/2$. The new pair has discrepancy less than $\varepsilon/2$ on $K$. On $O$ its discrepancy is at most $2^{J_d}\delta_{u,v}<\varepsilon/2$. Thus its maximum on $U(d)^2$ is less than $\varepsilon$, as required.
\end{proof}

\section{Approximating inverses by positive words}\label{sec:inverse}

There is a useful distinction between correcting the pair $(u,v)$ from the induction and constructing the auxiliary word $c$ in \eqref{eq:gluing}. We can apply \cref{lem:gluing} as many times as necessary to other pairs while constructing $c$. Only when we apply \eqref{eq:gluing} to $(u,v)$ do we incur a factor of two in its error bound.

\subsection{Measuring irreducibility}

For $d\ge2$, write $V=\mathfrak{su}(d)$ for the real space of traceless skew-Hermitian matrices. It has dimension $D=d^2-1$ and inner product $\br{X}{Z}=\tr(X^*Z)=-\tr(XZ)$. Write $\hs{Z}=\br{Z}{Z}^{1/2}$ for the Hilbert--Schmidt norm. Each $g\in U(d)$ acts orthogonally on $V$ by conjugation, $\Ad_g Z=gZg^{-1}$. We use the operator norm induced by $\hs{\cdot}$ for linear maps on $V$. In particular,
\begin{equation}\label{eq:ad-continuity}
 \hs{\Ad_gZ-\Ad_hZ}\le 2\norm{g-h}\hs{Z}
\end{equation}
by changing one factor at a time and using $\norm{g^{-1}-h^{-1}}=\norm{g-h}$.

A tuple $Y=(Y_1,\ldots,Y_m)$ of unitary matrices is irreducible if its only common invariant subspaces are $\{0\}$ and $\CC^d$. We measure irreducibility by the gap
\[
 \kappa(Y)=\min_{\substack{Z\in V\\ \hs{Z}=1}}\max_i\hs{\Ad_{Y_i}Z-Z}.
\]
The number $\kappa(Y)$ is positive exactly when $Y$ is irreducible. Indeed, a proper nonzero invariant subspace gives a commuting orthogonal projection $P$, hence a nonzero fixed vector $i(P-\tr(P)I/d)$ in $V$. Conversely, a nonzero fixed vector in $V$ is nonscalar, and its eigenspaces are invariant under every $Y_i$. By \eqref{eq:ad-continuity}, changing each matrix $Y_i$ by at most $\eta$ changes $\kappa(Y)$ by at most $2\eta$.

For a compact set $K$ of irreducible pairs, the minimum of $\kappa(A,B)$ on $K$ is positive. As $K$ approaches the reducible pairs, this minimum can tend to zero. Our strategy is to replace the two matrices by a tuple of words in them whose gap stays bounded below. To see why this helps, we first show how to invert a letter locally using any irreducible tuple.

\subsection{Cyclic shifts of a single word}

We start with an observation about powers.

\begin{lemma}\label{lem:powers}
For each $\theta>0$ there is an integer $N=N(d,\theta)$ such that every $G\in U(d)$ has $\norm{G^k-I}<\theta$ for some $1\le k\le N$. For $\theta=1/4$ one may take $N=32^d$.
\end{lemma}

\begin{proof}
Divide the unit circle into $q$ arcs of length $2\pi/q<\theta$. Among the exponents $0,\ldots,q^d$ there are two, $i<j$, for which $\lambda^i,\lambda^j$ lie in the same arc for each eigenvalue $\lambda$ of $G$. Thus $\norm{G^{j-i}-I}=\max_\lambda|\lambda^j-\lambda^i|<\theta$. For $\theta=1/4$ we can take $q=32$.
\end{proof}

In particular $G^{-1}$ is a limit of nonnegative powers $G^{k-1}$, since $\norm{G^{k-1}-G^{-1}}=\norm{G^k-I}$. Consequently, positive words in any finite tuple of unitaries are dense in the closed group generated by that tuple.

The exponent in \cref{lem:powers} depends on the matrix. Even for $X$ arbitrarily close to $I$, a large power $X^k$ can equal $-I$. Our task is to approximate $X^{-1}$ to arbitrary precision throughout a \emph{fixed} neighbourhood.

We use an idea from inverse-free quantum gate synthesis~\cite{BO18,BGT21}. The first-order error of an approximate inverse can be cancelled by adding conjugates of that error. Here the conjugating matrices must themselves come from positive words, and we also need uniformity as the matrices vary. A cyclic shift lets us conjugate by a prefix. If a word $W$ factors as $PQ$, then at any input $z$,
\[
 (QP)(z)=P(z)^{-1}W(z)P(z).
\]
If $W$ is close to $I$, its cyclic shifts have errors of equal size but possibly different directions. Our first task is to choose prefixes for which these errors nearly cancel to first order.

\begin{lemma}\label{lem:small-sum}
Let $H$ be a compact subgroup of $U(d)$ acting irreducibly on $\CC^d$. There are $p_1=I,p_2,\ldots,p_l$ in $H$, with repetitions allowed, such that
\[
 \left\|\sum_{i=1}^l\Ad_{p_i^{-1}}\big|_V\right\|<\tfrac14 .
\]
\end{lemma}

\begin{proof}
The Haar average of $\Ad_{p^{-1}}|_V$ projects onto the fixed vectors and hence vanishes. The convex hull of a compact set in finite dimension is compact~\cite[\S17]{Roc70}. We can therefore write $0=\sum_{i=1}^s\lambda_i\Ad_{q_i^{-1}}|_V$ for $q_i\in H$, $\lambda_i\ge0$ and $\sum_i\lambda_i=1$.

We need the sum itself to be small, since each factor in a product contributes once to the derivative. Fix an integer $Q>4s$. Divide $[0,1)^s$ into $Q^s$ boxes of side $1/Q$. Two of the $Q^s+1$ vectors of fractional parts of $j(\lambda_1,\ldots,\lambda_s)$, $0\le j\le Q^s$, lie in the same box. Subtracting gives an integer $r\ge1$ and nonnegative integers $n_i$ with $|n_i-r\lambda_i|<1/Q$. Thus $\sum_i n_i=r$, since the difference is an integer of modulus less than one. Also
\[
 \left\|\sum_i n_i\Ad_{q_i^{-1}}\big|_V\right\|
 \le \sum_i |n_i-r\lambda_i|<\tfrac14 .
\]
Repeat each $q_i$ exactly $n_i$ times. Multiplying the entire list on the left by the inverse of its first matrix makes that matrix $I$ and preserves the norm of the sum.
\end{proof}

\begin{proposition}\label{prop:local-inverse}
Let $Y^\circ\in U(d)^m$ be irreducible and let $X^\circ\in U(d)$ be arbitrary. There is an open neighbourhood $\mathcal N$ of $(Y^\circ,X^\circ)$ such that for every $\eta>0$ some positive word $f$ in $m+1$ letters satisfies
\[
 \pd{Xf(Y,X)}<\eta\qquad ((Y,X)\in\mathcal N).
\]
\end{proposition}

\begin{proof}
Let $H$ be the closure of the group generated by $Y^\circ$. Positive words in $Y^\circ$ are dense in $H$ by \cref{lem:powers}. Choose $p_1,\ldots,p_l$ as in \cref{lem:small-sum}. We will construct a positive word $W_0$ beginning with the target letter $X$ and mark prefixes $P_1,\ldots,P_l$ of $W_0$, starting with the empty prefix $P_1$. At the base point we want $W_0$ to evaluate close to $I$ and each $P_i$ close to $p_i$.

Keep these prefixes fixed. Given $W_k$, write $W_k=P_iQ_{i,k}$ at each marked cut and concatenate the cyclic shifts in order,
\[
 W_{k+1}=(Q_{1,k}P_1)(Q_{2,k}P_2)\cdots(Q_{l,k}P_l).
\]
The first factor is $W_k$ itself, so $W_{k+1}$ still begins with $W_0$. For example, the cuts before $R$, $S$ and $T$ in $W_0=RST$ give $W_1=(RST)(STR)(TRS)$. All subsequent cuts are made in the initial copy of $RST$.

At an input $z=(Y,X)$ set $g_i=P_i(z)$ and $g=(g_1,\ldots,g_l)$. The matrix values satisfy
\begin{equation}\label{eq:rotate}
 W_{k+1}(z)=\prod_{i=1}^l g_i^{-1}W_k(z)g_i .
\end{equation}
For $E\in V$ sufficiently small put
\[
 \mathcal R_g(E)=\log\left(\prod_{i=1}^l g_i^{-1}e^E g_i\right).
\]
Here and below we use the principal matrix logarithm near $I$. The logarithm of an element of $SU(d)$ close enough to $I$ is traceless, since its trace lies in $2\pi i\ZZ$ and is continuous there. For every $g$ we have $\mathcal R_g(0)=0$, and differentiating each factor at the identity gives
\[
 D\mathcal R_g(0)E=\sum_i\Ad_{g_i^{-1}}E.
\]
At $g=(p_1,\ldots,p_l)$ this derivative has norm less than $1/4$. By continuity of the derivative and the mean value inequality, there are $r>0$ and a neighbourhood of $(p_i)_i$ on which
\begin{equation}\label{eq:cyclic-bound}
  \hs{\mathcal R_g(E)}\le\tfrac12\hs{E}\qquad(\hs{E}\le r).
\end{equation}
If $W_k(z)=\zeta e^E$ with $|\zeta|=1$, then \eqref{eq:rotate} gives $W_{k+1}(z)=\zeta^l\exp(\mathcal R_g(E))$. Thus the traceless part of the logarithmic error contracts at every step.

We now choose $W_0$. Put $p_{l+1}=p_1$ and approximate each $p_i^{-1}p_{i+1}$ at $Y^\circ$ by a positive word $h_i$ in $Y$. Choose $s\ge1$ with $(X^\circ)^s$ close to $I$ and set
\[
 W_0=X^s h_1\cdots h_l,\qquad
 P_i=X^s h_1\cdots h_{i-1}\quad(2\le i\le l).
\]
The ideal products telescope to $p_i$ at each marked cut and to $I$ at the end. Hence, at $z^\circ=(Y^\circ,X^\circ)$, we can make $g$ close enough to $(p_i)_i$ for \eqref{eq:cyclic-bound} to hold and $W_0(z^\circ)$ close enough to $I$ to write $W_0(z^\circ)=\zeta e^{E_0}$ with $\hs{E_0}<r$. Here $E_0$ is obtained by subtracting the scalar part from the principal logarithm. By continuity these conditions hold on one fixed open neighbourhood $\mathcal N$ of $z^\circ$.

Every $W_k$ starts with $X$. Writing $W_k=Xf_k$ and using \eqref{eq:cyclic-bound} repeatedly, we obtain
\[
 \pd{Xf_k(z)}\le \hs{E_k(z)}\le 2^{-k}r\qquad(z\in\mathcal N),
\]
where $W_k(z)$ is a scalar multiple of $e^{E_k(z)}$ and we used $\norm{e^E-I}\le\hs{E}$ for skew-Hermitian $E$. Choosing $k$ large enough proves the result.
\end{proof}

\subsection{Using signed words to find inverse patches}\label{sec:ratios}

For an irreducible pair $(A,B)$, take $Y=(A,B)$ in \cref{prop:local-inverse}. Use $X=A$ and $X=B$ in turn, and intersect the two neighbourhoods after making these substitutions. The resulting inverse patches cover any compact set of irreducible pairs. Our first use of a finite subcover is to construct auxiliary words.

\begin{lemma}\label{lem:ratios}
On a compact set $K$ of irreducible pairs, every signed word is a uniform limit of ratios $pq^{-1}$ of positive words.
\end{lemma}

\begin{proof}
A product of two ratios contains a middle factor of the form $s^{-1}t$. We show how to move the inverse letters in this factor to the right.

Cover $K$ by finitely many inverse patches. Start with any two positive words $s,t$ and apply \cref{lem:gluing} on this cover, with any desired final error $\eta>0$. Each update keeps the two original prefixes. Thus for some positive $p,q$,
\[
 \norm{sp-tq}<\eta\quad\text{on }K,\qquad
 \norm{s^{-1}t-pq^{-1}}=\norm{tq-sp}<\eta .
\]
Substituting this approximation in the middle of a product gives
\[
 \norm{(us^{-1})(tv^{-1})-(up)(vq)^{-1}}
   =\norm{u(s^{-1}t-pq^{-1})v^{-1}}<\eta .
\]
The uniform closure of the ratios is therefore closed under multiplication. Interchanging the numerator and denominator gives the inverse. This group contains $a,b$, so it contains every signed word.
\end{proof}

How does this help, given that $pq^{-1}$ still contains an inverse? We need $p$ and $q$ only as two separate positive words. Indeed, for $Z\in V$ we have
\begin{equation}\label{eq:two-moves}
 \hs{\Ad_{pq^{-1}}Z-Z}=\hs{\Ad_{q^{-1}}Z-\Ad_{p^{-1}}Z}
 \le \hs{\Ad_p Z-Z}+\hs{\Ad_q Z-Z}.
\end{equation}
Thus if a ratio moves $Z$ appreciably, at least one of its two positive words does so.

\begin{proposition}\label{prop:patches}
For $d\ge2$, $m\ge1$ and $c>0$, there is an integer $J(d,m,c)$ with the following property. Suppose $K\subset U(d)^2$ is compact and there are signed words $w_1,\ldots,w_m$ such that
\[
 \kappa\bigl(w_1(x),\ldots,w_m(x)\bigr)\ge c\qquad(x\in K).
\]
Then $K$ can be covered by at most $J(d,m,c)$ inverse patches.
\end{proposition}

\begin{proof}
Choose a cover before specifying $K$ or the $w_i$. Consider all tuples
\[
 \mathcal T=\{(Y,A,B)\in U(d)^{2m+2}:\kappa(Y)\ge c/4\}.
\]
This space is compact and each $Y$ is irreducible. At each point apply \cref{prop:local-inverse} with the two targets $A,B$ and intersect the resulting neighbourhoods. Choose a finite subcover $\mathcal N_1,\ldots,\mathcal N_J$ of $\mathcal T$.

Now let $K$ and $w_i$ be given. Every pair in $K$ is irreducible, since any common invariant subspace of $A,B$ would also be invariant under all $w_i(x)$. By \cref{lem:ratios}, approximate $w_i$ uniformly on $K$ by $p_iq_i^{-1}$ to within $c/4$. By \eqref{eq:ad-continuity} the tuple of ratios has gap at least $c/2$. Thus \eqref{eq:two-moves} gives
\[
 Y(x)=(p_1(x),q_1(x),\ldots,p_m(x),q_m(x)),\qquad \kappa(Y(x))\ge c/4.
\]
The map $x\mapsto(Y(x),A,B)$ sends $K$ into $\mathcal T$. The preimage in $K$ of each $\mathcal N_j$ is an inverse patch. Indeed, substitute the positive words $p_i,q_i$ for the extra letters in the two inverse words valid on $\mathcal N_j$. The same substitution works on every component of the preimage. This gives the required cover.
\end{proof}

In the proof of \cref{lem:ratios} we may have used many patches to construct $p_i,q_i$. All these operations affect only the lengths of the auxiliary words. When we return to the original pair, we use just the $J$ sets obtained from $\mathcal T$. The remaining problem is to find a bound on $m$ and a positive lower bound on $c$ depending only on $d$.

\section{The inputs that remain after taking powers}\label{sec:exceptional}

For $x=(A,B)$ put $H_x=\overline{\langle A,B\rangle}$, the closed subgroup of $U(d)$ generated by the two original matrices. As a closed matrix group it has Lie algebra~\cite{Kna02}
\[
 \kx=\{X\in\mathfrak u(d):e^{tX}\in H_x\text{ for every }t\in\RR\},
\]
where $\mathfrak u(d)$ is the real space of skew-Hermitian matrices. We use $[g,h]=ghg^{-1}h^{-1}$ in the group and $[X,Y]=XY-YX$ in the Lie algebra. Put $\ad_X(Y)=[X,Y]$ and let $\hx=[\kx,\kx]$ be the real span of all brackets. For $X,Y\in\kx$ we have
\[
 [e^{tX},e^{tY}]=I+t^2[X,Y]+O(t^3).
\]
Thus $\hx$ records the directions produced by commutators near the identity.

\begin{proposition}\label{prop:exceptional}
If $x\notin\Ecal$, then $\hx$ is a nonabelian simple Lie algebra, acts irreducibly on $\CC^d$ and equals $\kx\cap V$.
\end{proposition}

Why do both decompositions in \eqref{eq:exceptional} occur? If the representation of $\kx$ contains inequivalent irreducible summands, the matrices may permute their types. A suitable power then gives a direct sum. If instead the representation consists of several copies of one irreducible summand, the action on that summand and the action on the space of copies give the two tensor factors. We first treat the case of a one-dimensional summand repeated $d$ times.

\subsection{When the projective image is finite}

\begin{lemma}\label{lem:commute}
If the image of a subgroup $H\subset U(d)$ in $U(d)/\TT I$ is finite, then $A^L$ and $B^L$ commute for all $A,B\in H$.
\end{lemma}

\begin{proof}
By \cref{lem:powers} there are $k,l\le32^d$ such that $X=A^k$ and $Y=B^l$ are within $1/4$ of $I$. It suffices to show that $X$ and $Y$ commute, since $k,l$ divide $L$.

Set $X_0=X$ and $X_{j+1}=[X_j,Y]$, using the group commutator. Then
\[
 \norm{X_{j+1}-I}=\norm{X_jY-YX_j}
 \le2\norm{X_j-I}\norm{Y-I}\le\tfrac12\norm{X_j-I}.
\]
Thus $X_j\to I$. Finiteness of the projective image implies that $X_j$ is eventually scalar.

We can now go backwards. If $X_{j+1}$ commutes with $Y$, then so does $X_jYX_j^{-1}=X_{j+1}Y$. For each spectral projection $P$ of $Y$, the projection $X_j P X_j^{-1}$ therefore commutes with $P$. Their distance is at most $2\norm{X_j-I}<1$. Two commuting orthogonal projections at distance less than one coincide, as we see by diagonalizing them simultaneously. Hence $X_j$ commutes with every spectral projection of $Y$ and thus with $Y$. Descending to $j=0$ gives the result.
\end{proof}

\subsection{Repeated summands and tensor products}

We use a simple fact about matrices. Suppose that $\CC^d=\CC^l\otimes\CC^m$ and that $g\in U(d)$ normalizes $I_l\otimes M_m(\CC)$. Then $g=g_1\otimes g_2$ for some $g_1\in U(l)$ and $g_2\in U(m)$. Indeed, write
\[
 g(I_l\otimes X)g^{-1}=I_l\otimes\alpha(X).
\]
The map $\alpha$ is a $*$-automorphism of $M_m(\CC)$. For the matrix units $E_{ij}$, choose a unit vector $v_1$ in the range of $\alpha(E_{11})$ and put $v_i=\alpha(E_{i1})v_1$. The matrix unit identities show that the $v_i$ are orthonormal and $\alpha(E_{ij})v_k=\delta_{jk}v_i$. Hence $\alpha$ is conjugation by the unitary $g_2$ with columns $v_i$. Now $(I_l\otimes g_2)^{-1}g$ commutes with $I_l\otimes M_m(\CC)$ and therefore belongs to $M_l(\CC)\otimes I_m$, as claimed.

\begin{proof}[Proof of \cref{prop:exceptional}]
Fix $x\notin\Ecal$ and write $H=H_x$, $\mathfrak k=\kx$. We consider the action of the real Lie algebra $\mathfrak k$ on the complex vector space $\CC^d$, taking invariant subspaces and commutants over $\CC$. Since the elements of $\mathfrak k$ are skew-Hermitian, every invariant subspace has an invariant orthogonal complement. Decompose $\CC^d$ into irreducible summands for $\mathfrak k$ and group together all equivalent summands. Each resulting isotypic component is the sum of all subrepresentations of its type and is independent of the decomposition.

Conjugation by any element of $H$ preserves $\mathfrak k$ and permutes these components. Every cycle has length at most $d$ and hence divides $L$. If there were two or more components, $A^L$ and $B^L$ would leave each invariant. This would put $x$ in $\Ecal$.

Thus we have $m$ copies of a single irreducible representation $\pi$ of dimension $l$. In a suitable basis $X\in\mathfrak k$ acts by $\pi(X)\otimes I_m$ on $\CC^l\otimes\CC^m$. If $l=1$, the Lie algebra is scalar. The identity component of the compact Lie group $H$ is generated by $\exp(\mathfrak k)$ and has finite index~\cite{Kna02}. Hence the projective image of $H$ is finite. By \cref{lem:commute}, $A^L$ and $B^L$ commute, so they are simultaneously diagonalizable, contrary to $x\notin\Ecal$.

If both $l$ and $m$ exceed one, the commutant of $\mathfrak k$ is $I_l\otimes M_m(\CC)$ by Schur's lemma. Since $H$ normalizes $\mathfrak k$, it also normalizes this commutant. The matrix argument above shows that $A$ and $B$ are tensor products in the same decomposition. So are their powers, again a contradiction. We conclude that $m=1$ and $\mathfrak k$ acts irreducibly.

The trace inner product on $\mathfrak k$ is invariant under unitary conjugation. Consequently the orthogonal complement of any ideal is an ideal, and the orthogonal complement of $[\mathfrak k,\mathfrak k]$ is the centre. The centre acts by scalars by Schur's lemma. Removing it leaves $\hx$ acting irreducibly, and since brackets are traceless we have $\hx=\mathfrak k\cap V$. In particular $\hx\ne0$ because $d\ge2$.

Finally, an orthogonal splitting into minimal ideals expresses $\hx$ as a sum of commuting nonabelian simple ideals. Indeed, orthogonal ideals commute, so a proper ideal of a summand would also be an ideal of the whole algebra, and an abelian summand would be central. Suppose there were at least two simple ideals. Conjugation by $H$ permutes them, and all cycle lengths are at most $d^2\le32^d$. Thus $A^L$ and $B^L$ normalize each ideal. Fix one of them, $\mathfrak s$. Its isotypic components are preserved by the other ideals because they commute with $\mathfrak s$. Irreducibility of $\hx$ leaves just one component. The irreducible summand for $\mathfrak s$ has dimension greater than one, and its multiplicity is greater than one as well, since the commutant contains another nonabelian ideal. Applying the same tensor product argument to $\mathfrak s$ and its two normalizers $A^L,B^L$ puts $x$ in $\Ecal$. This last contradiction proves simplicity.
\end{proof}

\subsection{The uniform gap we need}

For $x\notin\Ecal$, the only traceless skew-Hermitian matrix commuting with $\hx$ is zero. This is a qualitative statement at one input. To apply \cref{prop:patches}, we need a single list of words on a whole compact set, with a quantitative bound independent of that set.

\begin{proposition}\label{prop:certificate}
Let $n=3d^2$, $m_d=(d^2-1)n$ and $c_d=1/(16(d-1)\sqrt n)$. For every nonempty compact $K\subset U(d)^2\setminus\Ecal$, there are signed words $w_1,\ldots,w_{m_d}$ such that
\[
 \kappa\bigl(w_1(x),\ldots,w_{m_d}(x)\bigr)\ge c_d
 \qquad(x\in K).
\]
\end{proposition}

The words may depend on $K$. Once we prove this proposition, \cref{prop:patches} gives \cref{prop:bounded-cover} with $J_d=J(d,m_d,c_d)$.

Even a single eigenvalue illustrates the difficulty. Taking a high power of $e^{i\theta}$ can magnify a small angle, but the same power can send another angle back to zero. We will instead work with logarithms of matrices near $I$. In the Lie algebra we can first arrange for a bounded number of vectors to span $\hx$, and then adjust their lengths and relative positions before exponentiating. We must justify both the change of scale and the use of coefficients that vary with the input.

\section{Taking square roots of word maps}\label{sec:paths}

Fix a nonempty compact set $K\subset U(d)^2\setminus\Ecal$. For each $x\in K$, the Lie algebra $\hx$ in \cref{prop:exceptional} acts irreducibly on $\CC^d$. Its elements give directions in which we can move by an arbitrarily small amount. To use these directions we have to answer a question about uniformity. Given a determinant-one signed word map $w$ close to $I$, can we approximate the map
\[
  x\longmapsto \exp\bigl(t\log w(x)\bigr)
\]
by a single signed word on $K$, for any prescribed real $t$? At a single point the available group is $H_x$. On $K$, each approximating word must work at all points simultaneously.

Write $\Gamma$ for the uniform closure in $C(K,U(d))$ of the signed word maps. Multiplication and inversion are continuous in the uniform metric, so $\Gamma$ is a group. Every $\gamma\in\Gamma$ satisfies $\gamma(x)\in H_x$. As in \cref{sec:inverse}, we take the principal logarithm near $I$, now pointwise on $K$.

The small words used below are commutators, so they have determinant one. Their logarithms near $I$ lie in $V=\mathfrak{su}(d)$. This is precisely where conjugation can help us change scale. On the scalar direction $iI$, every conjugation acts as the identity, so an integer sum of conjugations acts by an integer. On $V$ we can arrange for all its eigenvalues to lie strictly between zero and one.

\begin{proposition}\label{prop:one-parameter}
There is a neighbourhood of the identity in $\Gamma$ such that every $SU(d)$-valued $\gamma$ in this neighbourhood satisfies
\[
  \exp(t\log\gamma)\in\Gamma\qquad(t\in\RR).
\]
\end{proposition}

Since $\Gamma$ is closed under integer powers and uniform limits, it suffices to construct the square root near $I$. We will use a contraction whose derivative is built from conjugations.

\subsection{Small words with no common fixed direction}\label{sec:small-words}

\begin{lemma}\label{lem:small-words}
For every $\zeta>0$ there are signed words $w_1,\ldots,w_q$ taking values in $SU(d)$ such that
\[
  \max_{1\le i\le q}\norm{w_i(x)-I}\le\zeta\qquad(x\in U(d)^2),
\]
and for each $x\in K$ the only $Z\in V$ commuting with every $w_i(x)$ is $0$.
\end{lemma}

\begin{proof}
We use powers and commutators, as in the construction of almost laws by Thom~\cite[Section~3]{Tho13}. Choose $N$ so that for each $G\in U(d)$ some power $G^k$, $1\le k\le N$, satisfies $\norm{G^k-I}\le1/8$. Choose an integer $b\ge1$ with $2^{1-b}\le\zeta$. Starting with $R=H$, for $j=1,\ldots,N$ in this order apply the replacement
\[
 R\longmapsto [R,G^j]\qquad b\,2^{N-j}\ \text{times}.
\]
Denote the resulting word by $W(G,H)$. Each commutator has determinant one. Each replacement multiplies $\norm{R-I}$ by at most two. For $j=k$ it multiplies it by at most $1/4$, since
\[
 \norm{[R,G^k]-I}=\norm{RG^k-G^kR}\le 2\norm{R-I}\norm{G^k-I}.
\]
The block with $j=k$ has length $l=b\,2^{N-k}$ and only $l-b$ replacements follow it. On entering this block we have $\norm{R-I}\le2$, regardless of the earlier blocks. Hence
\[
 \norm{W(G,H)-I}\le 2\cdot 4^{-l}2^{l-b}\le 2^{1-b}.
\]
The decreasing block lengths allow us to use the same word without knowing which power of $G$ is close to $I$.

Fix $x\in K$. Suppose $Z\in V$ commutes with $W(g(x),h(x))$ for every pair of signed words $g,h$. By density it commutes with $W(G,H)$ for all $G,H\in H_x$. To see what information this gives, vary only the second argument. At $R=I$ the derivative of $R\mapsto[R,G^j]$ is $I-\Ad_{G^j}$. For $Y\in\hx$ it follows that $Z$ commutes with
\begin{equation}\label{eq:directions}
 \left.\frac{d}{dt}W(G,e^{tY})\right|_{t=0}
   =\prod_{j=1}^N (I-\Ad_{G^j})^{b2^{N-j}}Y .
\end{equation}
All the factors commute, being polynomials in $\Ad_G$. These derivatives belong to $\hx$, and some derivative is nonzero. Indeed take $0\ne X\in\hx$. Since $\hx$ is simple, $\ad_X$ on $\hx$ is nonzero and skew-adjoint. It has an eigenvalue $i\omega\ne0$ over $\CC$. For $G=e^{sX}$ with $0<|s\omega|<2\pi/N$, none of the factors in \eqref{eq:directions} vanishes on the corresponding eigenvector. Thus the product is a nonzero real operator on $\hx$.

The span of the derivatives in \eqref{eq:directions} is invariant under $\Ad(H_x)$, by simultaneous conjugation of $G$ and $Y$. Differentiating this invariance along $e^{sX}$ for $X\in\hx$ shows that the span is an ideal of $\hx$. Simplicity now gives the whole of $\hx$. By irreducibility $Z$ is scalar, and its trace is zero, so $Z=0$.

For every $(x,Z)\in K\times\{Z\in V:\hs{Z}=1\}$ there is consequently a choice of $g,h$ for which $W(g(x),h(x))$ fails to commute with $Z$. This condition is open. A finite subcover gives the required list of words $W(g,h)$, each of determinant one.
\end{proof}

\subsection{A fraction of a logarithm}\label{sec:T}

To take a square root we want to multiply a logarithm by $1/2$. The operations available on words naturally give integer coefficients. For example, conjugating $\exp Y$ by $g$ gives $\exp(\Ad_gY)$, and multiplying such conjugates adds the exponents to first order. We use this observation to construct a linear map $T$ with
\begin{equation}\label{eq:T}
 T(x)=\sum_{j=1}^s n_j\Ad_{g_j(x)},\qquad
 \alpha I\le T(x)\le(1-\alpha)I\qquad(x\in K),
\end{equation}
where the $g_j$ are signed words, $n_j\in\ZZ$ and $0<\alpha<1/2$.

Take the words from \cref{lem:small-words} with $\zeta<1/4$ and consider the operators on $V$
\[
 D_i=(I-\Ad_{w_i})^*(I-\Ad_{w_i})=2I-\Ad_{w_i}-\Ad_{w_i}^{-1}.
\]
These operators are positive semidefinite, have no common nonzero kernel on $K$, and satisfy $\norm{D_i}\le4\zeta^2<1/4$ by \eqref{eq:ad-continuity}. The number $q$ of words may grow as $\zeta$ decreases. Once the list is fixed, taking powers makes the norms smaller while preserving the kernels. Choose $p$ with $q4^{-p}<1$ and put $T=\sum_i D_i^p$. Then $T$ is positive definite at every point of $K$ and $\norm{T}<1$. Compactness gives a common $\alpha$ in \eqref{eq:T}. Expanding the powers gives the integer coefficients there, since $\Ad_g\Ad_h=\Ad_{gh}$.

For $x\in K$ define
\begin{equation}\label{eq:operation}
 \Phi_x(W)=\prod_{j=1}^s g_j(x) W^{n_j}g_j(x)^{-1}.
\end{equation}
Thus $\Phi_x(I)=I$ and $\Phi_x(e^Y)=I+T(x)Y+O(\hs{Y}^2)$ near zero. In particular, applying $\Phi_x$ pointwise to an element of $\Gamma$ again gives an element of $\Gamma$.

\subsection{Halving by parity}\label{sec:halving}

We first solve the linear equation $2E=Y$ by updating a single vector. A parity argument suggests the update. Suppress $x$ and split $Y$ into $TY$ and $(I-T)Y$, then repeat the splitting on both parts. Label the two branches $0$ and $1$, respectively. At depth $k$ let $E_k$ and $O_k$ be the sums of the terms whose paths have taken branch $0$ an even and an odd number of times, respectively. For example, $E_2=T^2Y+(I-T)^2Y$ comes from paths $00$ and $11$.

\begin{figure}[!htb]
\centering
\begin{tikzpicture}[>=Stealth, node distance=37mm,
  every state/.style={draw=Navy,thick,minimum size=9mm,fill=Navy!3,text=Navy,inner sep=2pt},
  every edge/.style={draw=Teal,thick,->}]
  \node[state,initial,accepting,initial text={},initial distance=9mm] (E) {$E$};
  \node[state,right=of E] (O) {$O$};
  \path (E) edge[bend left=24] node[above] {$0\quad T$} (O)
            edge[loop above,looseness=5] node[above] {$1\quad I-T$} (E)
        (O) edge[bend left=24] node[below] {$0\quad T$} (E)
            edge[loop above,looseness=5] node[above] {$1\quad I-T$} (O);
\end{tikzpicture}
\caption{A two-state automaton selects the terms in the linear splitting. Each edge gives a branch and its linear operator. Starting with $Y$ in state $E$, the sum over accepted paths of length $k$ is $E_k$.}
\label{fig:parity}
\end{figure}
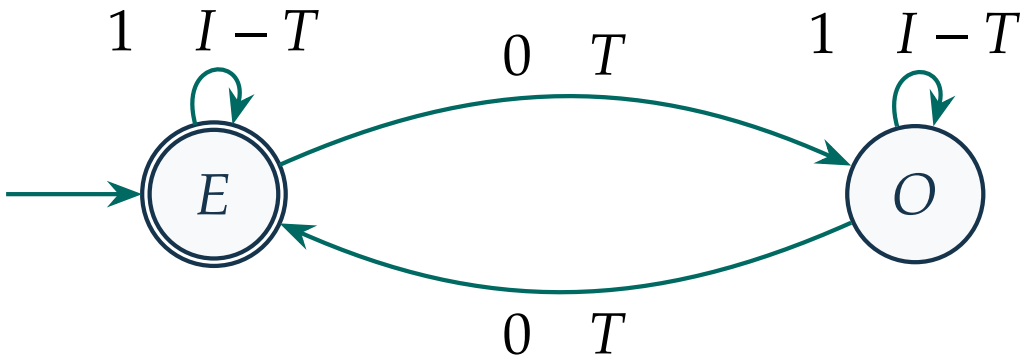

A two-state automaton keeps track of the parity, as shown in \cref{fig:parity}. Each split preserves the sum, so $E_k+O_k=Y$. The paths ending in the even state come from the even state via branch $1$ or from the odd state via branch $0$. Hence
\[
 E_{k+1}=(I-T)E_k+TO_k=E_k+T(Y-2E_k),\qquad E_0=Y .
\]
In particular,
\begin{equation}\label{eq:parity}
 E_k-\tfrac12 Y=(I-2T)^k\,\tfrac12 Y .
\end{equation}
By \eqref{eq:T}, $\norm{I-2T}\le1-2\alpha<1$, so $E_k\to Y/2$ uniformly for bounded $Y$. The correction $T(Y-2E_k)$ depends only on the current error in $2E=Y$. In the group, we can apply $\Phi_x$ to the error in the corresponding equation $u^2=\gamma$.

\begin{proof}[Proof of \cref{prop:one-parameter}]
Take an $SU(d)$-valued $\gamma\in\Gamma$ sufficiently close to the identity. Set $u_0=\gamma$ and define pointwise
\begin{equation}\label{eq:root-update}
 u_{k+1}(x)=u_k(x)\,\Phi_x\bigl(u_k(x)^{-2}\gamma(x)\bigr).
\end{equation}
Each $u_k$ in \eqref{eq:root-update} belongs to $\Gamma$ and takes values in $SU(d)$. The factor $u_k^{-2}\gamma$ measures the error in $u_k^2=\gamma$. At the desired root this factor is exactly $I$, so the update fixes the root. We need only check that the update contracts near it.

Write $Y=\log\gamma(x)$ and use logarithmic coordinates for the iterate. For small $X,Y\in V$ the update is the map
\[
 \Psi_x(X,Y)=\log\bigl(e^X\Phi_x(e^{-2X}e^Y)\bigr).
\]
It satisfies $\Psi_x(Y/2,Y)=Y/2$. Moreover, $\log(e^{-2X}e^Y)$ has linear part $Y-2X$. By \eqref{eq:operation} the linear part of $\Psi_x$ is therefore $X+T(x)(Y-2X)$. Its derivative in the first variable at $(0,0)$ is $I-2T(x)$, exactly the operator in \eqref{eq:parity}. The map and its first derivative are continuous in all three variables for $x\in K$ and $X,Y$ sufficiently small. By compactness we may choose $r_K>0$ such that for $\hs{X},\hs{Y}\le r_K$ the map is defined and
\[
 \norm{D_X\Psi_x(X,Y)}\le1-\alpha \qquad(x\in K).
\]
For $\max_{x\in K}\hs{\log\gamma(x)}\le r_K$, the ball of centre $Y/2$ and radius $\hs{Y}/2$ contains $Y$ and lies in the ball of radius $r_K$ about zero. The mean value inequality gives
\[
 \hs{\Psi_x(X,Y)-Y/2}\le(1-\alpha)\hs{X-Y/2}
\]
on this ball. Thus the iterates stay there and converge uniformly in $x$ to $Y/2$ in logarithmic coordinates. Closedness of $\Gamma$ gives $\exp(\half\log\gamma)\in\Gamma$.

We can take successive square roots since each logarithm is half as large as the preceding one. Integer powers now give $\exp(t\log\gamma)\in\Gamma$ for dyadic rationals $t$. For real $t$, take a sequence of dyadic rationals tending to $t$. The corresponding exponentials converge uniformly on $K$ since $\log\gamma$ is bounded.
\end{proof}

\section{A uniform bound for the number of corrections}\label{sec:certificate}

We now prove \cref{prop:certificate}. There are two difficulties in using the small words of \cref{lem:small-words}. Their number may depend on $K$, and the movement they produce in some directions may be arbitrarily small. We first bound the number of directions needed to span $\hx$. We then obtain a uniform lower bound on the movement in $V$.

\subsection{A fixed number of spanning fields}\label{sec:spanning}

Call a continuous map $f:K\to V$ a field and put
\[
 \Lcal=\{f\in C(K,V):\exp(tf)\in\Gamma\text{ for every }t\in\RR\}.
\]
By the definition of $\kx$, each $f\in\Lcal$ satisfies $f(x)\in\kx\cap V=\hx$. The set $\Lcal$ is a closed real Lie algebra. Indeed, closure under real multiples and uniform limits follows from the definition. For addition and Lie brackets use
\[
 \bigl(e^{tf/l}e^{tg/l}\bigr)^l\longrightarrow e^{t(f+g)},\qquad
 \bigl[e^{tf/l},e^{g/l}\bigr]^{l^2}\longrightarrow e^{t[f,g]} .
\]
For fixed $t$ both limits are uniform on $K$. By Taylor expansion the individual factors differ from $e^{t(f+g)/l}$ and $e^{t[f,g]/l^2}$ by $O(l^{-2})$ and $O(l^{-3})$, respectively, and the errors add under multiplication by unitaries. Also $\Ad_w f$ belongs to $\Lcal$ for every signed word $w$, by conjugation in $\Gamma$.

\begin{lemma}\label{lem:spanning}
There are $n=3d^2$ fields $Y_1,\ldots,Y_n\in\Lcal$ such that
\[
 \spn_{\RR}\{Y_1(x),\ldots,Y_n(x)\}=\hx \qquad(x\in K).
\]
\end{lemma}

\begin{proof}
Apply \cref{lem:small-words} again, this time with $\zeta$ small enough for \cref{prop:one-parameter}. This second choice matters because the radius $r_K$ was determined using the first list. The logarithms of the new words belong to $\Lcal$ and extend to smooth maps on $U(d)^2$, since the words are uniformly close to $I$ there. At each $x\in K$ at least one logarithm is nonzero.

Include all conjugates of these fields by signed words of length at most $D=d^2-1$. To see that their values span $\hx$, fix $x$ and consider the increasing spans obtained by allowing lengths $0,1,\ldots,D$. Once two consecutive spans agree, the first of them is invariant under $\Ad_{A^{\pm1}}$ and $\Ad_{B^{\pm1}}$, and hence under $\Ad(H_x)$. It is then an ideal of $\hx$. The initial span is nonzero and the dimension is at most $D$, so equality occurs by length $D$. Simplicity gives the assertion.

Denote the resulting fields by $f_1,\ldots,f_M$. We need one choice of $n$ real linear combinations that works for all $x$. Let $\Xi\in\RR^{n\times M}$ be the coefficient matrix. If the combinations fail to span at $x$, some unit vector $v\in V$ is orthogonal to all of them but not to all the $f_i(x)$. In other words,
\[
  b(x,v)=\bigl(\br{v}{f_i(x)}\bigr)_{i=1}^M\ne0,\qquad \Xi b(x,v)=0 .
\]
Where $b_j\ne0$, the last equation determines column $j$ of $\Xi$ from $x,v$ and the other $M-1$ columns. All the excluded matrices thus lie in the union of $M$ smooth images of dimension at most
\[
  \underbrace{2d^2}_{x}+\underbrace{(D-1)}_{v}+\underbrace{n(M-1)}_{\text{free entries}}
   =nM-2<nM .
\]
The smooth extensions allow $x$ to range over the ambient manifold $U(d)^2$. The images have Lebesgue measure zero~\cite[Chapter~6]{Lee13}. On a compact coordinate box each map is Lipschitz, so a subdivision into cubes of side $\delta$ covers its image by $O(\delta^{-(nM-2)})$ balls of radius $O(\delta)$ in $\RR^{nM}$. Their total volume tends to zero. Countably many boxes suffice. Choose $\Xi$ outside this null set.
\end{proof}

\subsection{Which variable coefficients can we use?}\label{sec:frames}

A spanning family can still have very small components in some directions. At a single point we could orthonormalize a basis. On $K$ the coefficients needed to normalize the fields vary with $x$, while the real linear combinations in $\Lcal$ have constant coefficients. We will see how to obtain the particular functions of $x$ that normalization requires.

First fix a nonempty compact set $F\subset K$ on which $\dim\hx=r$ is constant. In \cref{sec:strata} we apply this construction where the dimension is smallest. The words chosen there retain a positive gap on a neighbourhood of that set. Once we remove the neighbourhood, the minimum dimension increases if any points remain.

Let $\Lcal_F$ be the uniform closure of the restrictions of $\Lcal$ to $F$. This is still a real Lie algebra, invariant under conjugation by signed words. If $f\in\Lcal_F$, then $\exp(tf)$ can be approximated uniformly on $F$ by signed words, by first approximating $f$ with restrictions of fields in $\Lcal$. The spaces $\hx$ vary continuously on $F$. Indeed, around any point we can select $r$ of the spanning fields that remain independent and use Gram--Schmidt to obtain a continuous local orthonormal basis.

We use the negative Killing form on the real Lie algebra $\hx$,
\[
 B_x(X,Y)=-\tr_{\hx}(\ad_X\ad_Y)\qquad (X,Y\in\hx).
\]
Here $\tr_{\hx}$ denotes the trace of an operator on the $r$-dimensional real space $\hx$. For a basis $e_1,\ldots,e_r$ orthonormal in the matrix inner product inherited from $V$, skew-adjointness of $\ad_X$ gives
\[
 B_x(X,X)=\sum_{a=1}^r\hs{[X,e_a]}^2 .
\]
This vanishes only for $X=0$ since $\hx$ has zero centre. Thus $B_x$ is an inner product, invariant under every automorphism of $\hx$.

The advantage of this inner product is that we can recover a trace by averaging conjugates. Here the exclusion of tensor products becomes important. If $\hx$ had several simple ideals preserved by $A$ and $B$, projection onto any one of them would survive the averaging, and the limit need not be scalar.

\begin{lemma}\label{lem:multipliers}
For $f,g,h\in\Lcal_F$, the field $x\mapsto B_x(f(x),g(x))h(x)$ belongs to $\Lcal_F$.
\end{lemma}

\begin{proof}
At $x=(A,B)$ the restrictions $R_A,R_B$ of $\Ad_A,\Ad_B$ to $\hx$ preserve the matrix norm $\hs{\cdot}$. On $\operatorname{End}_{\RR}(\hx)$ use the induced Hilbert--Schmidt norm
\[
 \norm{U}_{\mathrm{End}}^2=\sum_{a=1}^r\hs{Ue_a}^2 .
\]
Conjugation by $R_A$ or $R_B$ preserves this norm. Consider the average
\[
  \mathcal M_x(U)=\tfrac13\bigl(U+R_A U R_A^{-1}+R_B U R_B^{-1}\bigr).
\]
It fixes scalar operators and preserves $\tr_{\hx}$. We claim that $\norm{\mathcal M_x(U)}_{\mathrm{End}}<\norm{U}_{\mathrm{End}}$ whenever $U\ne0$ and $\tr_{\hx} U=0$. Equality would force the three terms of equal norm to coincide. Then $U$ would commute with $R_A,R_B$, hence with $\Ad(H_x)|_{\hx}$ and, by differentiation, with every $\ad_X$ on $\hx$.

Since each $\ad_X$ is skew-adjoint, the symmetric and skew-symmetric parts of $U$ also commute with it. The eigenspaces of the symmetric part are ideals, so this part is scalar by simplicity. For the skew-symmetric part $J$, commutation with $\ad_Y$ gives
\[
 [JX,Y]=-\ad_Y(JX)=-J\ad_Y X=J[X,Y].
\]
Hence $\ad_{JX}=J\ad_X$. The left side is skew-adjoint and the right side is self-adjoint, being a product of commuting skew-adjoint operators. Both vanish. Thus $JX$ is central for every $X$, so $J=0$. This leaves only a scalar $U$, which must vanish if its trace is zero.

In local orthonormal bases the norm of $\mathcal M_x$ on the traceless subspace depends continuously on $x$. Compactness gives a common upper bound strictly below one. Consequently
\[
 \mathcal M_x^l(U)\longrightarrow \frac{\tr_{\hx} U}{r} I_{\hx}
\]
uniformly on $F$ for bounded operator fields $U$. Take $U=-\ad_f\ad_g$ on each fibre. Expanding the average, each term of $\mathcal M_x^l(U)h$ has the form
\[
 -[\Ad_w f,[\Ad_w g,h]]
\]
up to a constant coefficient, for a word $w$ independent of $x$. These fields belong to $\Lcal_F$. Passing to the limit and multiplying by the constant $r$ gives the assertion.
\end{proof}

We can now normalize all $n$ fields together. The following identity plays the role of expansion in an orthonormal basis, with the advantage that we can keep the same list even when different subfamilies are needed to span at different points.

\begin{lemma}\label{lem:parseval}
There are $Z_1,\ldots,Z_n\in\Lcal_F$ such that for every $x\in F$
\begin{equation}\label{eq:parseval}
 \sum_{j=1}^n B_x(Z_j(x),X)\,Z_j(x)=X\qquad(X\in\hx).
\end{equation}
\end{lemma}

\begin{proof}
Suppress $x$ and define $S X=\sum_j B_x(Y_j,X)Y_j$ on $\hx$. This is positive definite for $B_x$ because the $Y_j$ span $\hx$. By \cref{lem:multipliers}, $S$ maps $\Lcal_F$ into itself. Its eigenvalues at all points of $F$ lie in a common compact subinterval of $(0,\infty)$ by continuity and compactness. In local orthonormal bases the Gram matrix of $B_x$ is continuous and positive definite. By compactness, $X\mapsto B_x(X,X)^{1/2}$ and $X\mapsto\hs{X}$ are uniformly equivalent norms on $F$. Let $p_l$ be real polynomials converging uniformly to $z^{-1/2}$ on the common spectral interval. Then $p_l(S)Y_j\in\Lcal_F$ converges uniformly in the matrix norm to $Z_j=S^{-1/2}Y_j$. Hence $Z_j\in\Lcal_F$, and the operator on the left of \eqref{eq:parseval} is $S^{-1/2}SS^{-1/2}=I$.
\end{proof}

A family satisfying \eqref{eq:parseval} is called a \emph{Parseval frame}. Equivalently, $\sum_j B_x(Z_j,X)^2=B_x(X,X)$ for all $X\in\hx$, by polarization.

\subsection{A lower bound independent of the input}\label{sec:casimir}

At this point we have normalized the fields \emph{inside} $\hx$. The gap $\kappa$, however, tests every direction of $V$, including those outside $\hx$. The next estimate makes this passage possible.

\begin{lemma}\label{lem:casimir}
Let $\HH\subset V$ be a simple Lie algebra acting irreducibly on $\CC^d$. If $Z_1,\ldots,Z_n$ is a Parseval frame for the negative Killing form on $\HH$, then
\begin{equation}\label{eq:gap-lie}
 \sum_{j=1}^n\hs{[Z_j,v]}^2\ge\tfrac14\hs{v}^2\qquad(v\in V).
\end{equation}
Moreover, for $t_d=1/(d-1)$,
\[
 \kappa\bigl(e^{t_dZ_1},\ldots,e^{t_dZ_n}\bigr)\ge \frac{t_d}{4\sqrt n}.
\]
\end{lemma}

\begin{proof}
Let $e_1,\ldots,e_r$ be an orthonormal basis for the negative Killing form $B_{\HH}$ and put $\rho_a=\ad_{e_a}|_V$. The operator
\[
 \mathcal C=-\sum_a\rho_a^2=\sum_a\rho_a^*\rho_a
\]
is the Casimir operator for this action. Its kernel is zero, since any $v\in V$ commuting with $\HH$ is scalar by irreducibility and has trace zero. Also $\mathcal C$ commutes with each $\rho_b$. Indeed, the sum is unchanged by an orthogonal change of basis in $\HH$. Conjugating by $e^{s e_b}$ induces just such a change, and differentiation at $s=0$ gives the commutation relation.

The definition and invariance of $B_{\HH}$ give
\[
 \sum_{a,b} B_{\HH}([e_a,e_b],X)^2
   =\sum_a B_{\HH}([X,e_a],[X,e_a])
   =-\tr_{\HH}(\ad_X^2)=B_{\HH}(X,X).
\]
Thus the brackets $[e_a,e_b]$ themselves form a Parseval frame. For any such frame $(W_i)$, the sum $\sum_i\hs{[W_i,v]}^2$ equals $\sum_a\hs{\rho_a v}^2$, by applying the Parseval identity to each coordinate of the linear map $X\mapsto[X,v]$. In particular, we may use the bracket frame and the identity $\ad_{[e_a,e_b]}|_V=[\rho_a,\rho_b]$. For an eigenvector $\mathcal Cv=\lambda v$ we obtain
\[
 \begin{aligned}
 \lambda\hs{v}^2
   &=\sum_{a,b}\hs{[\rho_a,\rho_b]v}^2\\
   &\le4\sum_{a,b}\hs{\rho_a\rho_bv}^2
     =4\sum_b\br{\mathcal C\rho_bv}{\rho_bv}
     =4\lambda^2\hs{v}^2 .
 \end{aligned}
\]
The inequality uses $\hs{P-Q}^2\le2\hs{P}^2+2\hs{Q}^2$ and the symmetry of the sum in $a,b$. The last equality uses $\mathcal C\rho_b v=\lambda\rho_b v$. Since $\lambda>0$, we have $\lambda\ge1/4$. Applying the same frame identity to the $Z_j$ proves \eqref{eq:gap-lie}.

To pass to exponentials we bound the spread of the eigenvalues of each $Z=Z_j$. The Parseval identity gives
\[
 B_{\HH}(Z,Z)^2\le\sum_i B_{\HH}(Z_i,Z)^2=B_{\HH}(Z,Z).
\]
Thus $\norm{\ad_Z|_{\HH}}_{\mathrm{End}}^2=B_{\HH}(Z,Z)\le1$. In particular, $\hs{[Z,X]}\le\hs{X}$ for $X\in\HH$.

Diagonalize $Z$ with eigenvalues $i\theta_1,\ldots,i\theta_d$, where $\theta_1\le\cdots\le\theta_d$. For each $k<d$, irreducibility gives an $X\in\HH$ with $X_{lm}\ne0$ for some $l\le k<m$. Otherwise the first $k$ coordinate vectors would span an invariant subspace. Each application of $\ad_Z$ multiplies this entry by $i(\theta_l-\theta_m)$. Since every iterate stays in $\HH$, for all integers $p\ge1$ we have
\[
 |\theta_l-\theta_m|^p |X_{lm}|
  = |(\ad_Z^p X)_{lm}|\le\hs{\ad_Z^p X}\le\hs{X}.
\]
It follows that $\theta_{k+1}-\theta_k\le\theta_m-\theta_l\le1$. Summing over the $d-1$ cuts gives $\theta_d-\theta_1\le d-1$.

Consequently $|t_d(\theta_l-\theta_m)|\le1$ for every $l,m$. Conjugation by $e^{t_d Z}$ multiplies $v_{lm}$ by $e^{it_d(\theta_l-\theta_m)}$. Applying $|e^{iu}-1|\ge|u|/2$ for $|u|\le1$ to each entry gives
\[
 \hs{\Ad_{\exp(t_d Z)}v-v}\ge\tfrac12 t_d\hs{[Z,v]} .
\]
Square and sum over $j$. By \eqref{eq:gap-lie} the sum is at least $t_d^2\hs{v}^2/16$, so for each unit $v$ at least one displacement is at least $t_d/(4\sqrt n)$.
\end{proof}

\subsection{When the dimension of the Lie algebra varies}\label{sec:strata}

\begin{proof}[Proof of \cref{prop:certificate}]
The dimension of $\hx$ is the rank of the continuous matrix with columns $Y_1(x),\ldots,Y_n(x)$ from \cref{lem:spanning}. On any nonempty compact remainder $K'\subset K$, the set $F$ where this rank takes its minimum is compact, since the condition that a matrix have rank at most $r$ is closed.

On $F$, choose the frame given by \cref{lem:parseval}. By \cref{lem:casimir} its exponentials have gap at least $t_d/(4\sqrt n)$. Approximate each exponential uniformly on $F$ by a signed word to within $t_d/(16\sqrt n)$. By \eqref{eq:ad-continuity} the resulting tuple has gap at least $t_d/(8\sqrt n)=2c_d$. Thus the relatively open subset of $K'$ where this tuple has gap greater than $c_d$ contains all of $F$.

Start with $K'=K$, retain these $n$ words and remove that open subset. If a nonempty compact remainder is left, its minimum rank has strictly increased. The ranks range from $1$ to $D$, so we need at most $D$ such choices. Put all the selected words in one list and append empty words if necessary to make its length $Dn$. Every point is covered at some stage, and appending entries cannot decrease $\kappa$. This is the required tuple on $K$.
\end{proof}

Thus \cref{prop:patches} bounds the number of inverse patches by $J(d,m_d,c_d)$ for every compact remainder $K$. This proves \cref{prop:bounded-cover} and completes the proof of \cref{thm:main}.

\section{Concluding remarks}\label{sec:conclusion}

For every fixed number of states, there are two different words for which even the largest possible difference in acceptance probabilities is arbitrarily small. This holds even when the automaton is designed with full knowledge of the two words.

The proof separates two costs of constructing a positive almost law. Forming auxiliary words may require many local inverse approximations. These operations increase the lengths of the words. Only the corrections applied directly to the pair can double a previously obtained error, and their number admits a bound depending on the dimension alone.

The sequence in \cref{cor:sequence} has an effective description. For each $N$, enumerate balanced pairs by length and then lexicographically, and take the first pair with $S_N(u,v)<1/N$. By compactness this test is equivalent to
\[
 \norm{(u(A,B)-v(A,B))\xi}^2<1/N^2
\]
for all $A,B\in U(N)$ and all unit vectors $\xi$. The conditions are polynomial in the real and imaginary parts of the entries, with rational coefficients. Quantifier elimination over the reals decides the test~\cite{Tar51,BPR06}, and \cref{thm:main} guarantees termination.

How long must the words be? Even for $d=2$, it would be useful to bound the minimum length of a balanced pair with $S_d(u,v)<\varepsilon$ as a function of $\varepsilon$. For exact separation, a concrete first question is to determine the shortest pair that no three-state MO-QFA separates exactly.

\clearpage
\bibliographystyle{alpha}
\bibliography{references}

@misc{BMY16,
  author       = {Belovs, Aleksandrs and Montoya, Juan Andr{\'e}s and Yakary{\i}lmaz, Abuzer},
  title        = {Can one quantum bit separate any pair of words with zero-error?},
  year         = {2016},
  howpublished = {arXiv:1602.07967}
}

@misc{CW26,
  author       = {Chen, Zeyu and Wu, Junde},
  title        = {Exact separation of words via trace geometry},
  year         = {2026},
  howpublished = {arXiv:2603.29411, version 2}
}

@misc{Arn26,
  author       = {Arnous, Ibrahim},
  title        = {A counterexample to exact word separation by two-state quantum finite automata},
  year         = {2026},
  howpublished = {Preprint, Zenodo, version 2, doi:10.5281/zenodo.24601703}
}

@article{MC00,
  author  = {Moore, Cristopher and Crutchfield, James P.},
  title   = {Quantum automata and quantum grammars},
  journal = {Theoretical Computer Science},
  volume  = {237},
  number  = {1--2},
  pages   = {275--306},
  year    = {2000}
}

@article{Tho13,
  author  = {Thom, Andreas},
  title   = {Convergent sequences in discrete groups},
  journal = {Canadian Mathematical Bulletin},
  volume  = {56},
  number  = {2},
  pages   = {424--433},
  year    = {2013}
}

@book{Kna02,
  author    = {Knapp, Anthony W.},
  title     = {Lie Groups Beyond an Introduction},
  edition   = {Second},
  series    = {Progress in Mathematics},
  volume    = {140},
  publisher = {Birkh{\"a}user},
  address   = {Boston},
  year      = {2002}
}

@book{Lee13,
  author    = {Lee, John M.},
  title     = {Introduction to Smooth Manifolds},
  edition   = {Second},
  series    = {Graduate Texts in Mathematics},
  volume    = {218},
  publisher = {Springer},
  address   = {New York},
  year      = {2013}
}

@book{Roc70,
  author    = {Rockafellar, R. Tyrrell},
  title     = {Convex Analysis},
  publisher = {Princeton University Press},
  address   = {Princeton},
  year      = {1970}
}

@book{Tar51,
  author    = {Tarski, Alfred},
  title     = {A Decision Method for Elementary Algebra and Geometry},
  edition   = {Second},
  publisher = {University of California Press},
  address   = {Berkeley and Los Angeles},
  year      = {1951}
}

@book{BPR06,
  author    = {Basu, Saugata and Pollack, Richard and Roy, Marie-Fran{\c{c}}oise},
  title     = {Algorithms in Real Algebraic Geometry},
  edition   = {Second},
  series    = {Algorithms and Computation in Mathematics},
  volume    = {10},
  publisher = {Springer},
  address   = {Berlin},
  year      = {2006}
}

@inproceedings{BO18,
  author    = {Bouland, Adam and Ozols, Maris},
  title     = {Trading Inverses for an Irrep in the {Solovay--Kitaev} Theorem},
  booktitle = {13th Conference on the Theory of Quantum Computation, Communication and Cryptography (TQC 2018)},
  series    = {Leibniz International Proceedings in Informatics},
  volume    = {111},
  publisher = {Schloss Dagstuhl -- Leibniz-Zentrum f{\"u}r Informatik},
  pages     = {6:1--6:15},
  year      = {2018},
  doi       = {10.4230/LIPIcs.TQC.2018.6}
}

@misc{BGT21,
  author       = {Bouland, Adam and Giurgic{\u{a}}-Tiron, Tudor},
  title        = {Efficient universal quantum compilation: An inverse-free {Solovay--Kitaev} algorithm},
  year         = {2021},
  howpublished = {arXiv:2112.02040}
}

\end{document}